\documentclass[11pt,reqno]{amsart}
\usepackage[margin=1in]{geometry}
\usepackage{amsmath, amssymb, amsthm, amsfonts}
\usepackage{booktabs}
\usepackage{enumitem}
\usepackage{hyperref}
\hypersetup{
	colorlinks=true,
	linkcolor=blue,
	citecolor=blue,
	urlcolor=black
}
\usepackage{mathtools}
\usepackage{array}

\theoremstyle{plain}
\newtheorem{theorem}{Theorem}[section]
\newtheorem{proposition}[theorem]{Proposition}
\newtheorem{lemma}[theorem]{Lemma}
\newtheorem{corollary}[theorem]{Corollary}
\newtheorem{maintheorem}[theorem]{Main Theorem}

\theoremstyle{definition}
\newtheorem{definition}[theorem]{Definition}
\newtheorem{example}[theorem]{Example}

\theoremstyle{remark}
\newtheorem{remark}[theorem]{Remark}

\newcommand{\RR}{\mathbb{R}}
\newcommand{\CC}{\mathbb{C}}
\newcommand{\FF}{\mathbb{F}}
\newcommand{\Fq}{\mathbb{F}_q}
\newcommand{\Fqsq}{\mathbb{F}_{q^2}}
\newcommand{\Fqcu}{\mathbb{F}_{q^3}}
\newcommand{\Fqbar}{\overline{\mathbb{F}}_q}
\newcommand{\Jac}{\mathrm{rad}}
\newcommand{\T}{T_2}
\newcommand{\GL}{\mathrm{GL}}
\newcommand{\Aut}{\mathrm{Aut}}
\newcommand{\LL}{\ell\ell}

\title[Near-Trinions over Finite Fields]{%
	Near-Trinions over Finite Fields:\\
	Classification of Three-Dimensional Unital Associative $\Fq$-Algebras}

\author{Joel A.\ Shelton}
\address{Department of Mathematics, Tusculum University,
	60 Shiloh Road, Greeneville, TN 37745, USA}
\email{jshelton@tusculum.edu}



\date{Preprint, 2026}

\begin{document}
	
	\begin{abstract}
		A \emph{near-trinion} is a three-dimensional unital associative algebra. 
		The classification of near-trinions over the real numbers yields exactly six
		isomorphism classes, organized by the Jacobson radical dimension into three strata.
		The present paper extends this classification to all finite fields $\Fq$: for
		every prime power $q$, there are exactly seven $\Fq$-algebra isomorphism classes.
		The argument retains the radical stratification of the real case, with one
		structural modification: Wedderburn's little theorem replaces Frobenius'
		theorem in the semisimple stratum, admitting the cubic field extension $\Fqcu$
		as a third semisimple algebra with no real counterpart.
		The $d = 1$ and $d = 2$ strata are characteristic-independent.
		For each class we compute the unit-group order and automorphism group order as
		explicit polynomials in $q$; these constitute the quantitative content of the
		paper beyond the existence count.
		A unified formula $\#\{\text{near-trinions over }k\} = N_{\mathrm{ss}}(k) + 4$,
		where $N_{\mathrm{ss}}(k)$ counts semisimple three-dimensional $k$-algebras,
		holds over every field, recovering the counts $5$, $6$, $7$, $\infty$
		over $\CC$, $\RR$, $\Fq$, and $\mathbb{Q}$.
		A Galois-descent derivation explains the constant: Lang's theorem forces
		a unique $\Fq$-form of each non-semisimple class, while the \'etale
		class contributes the three conjugacy classes of $S_3$.
	\end{abstract}
	
	\maketitle
	
	\section{Introduction}\label{sec:intro}
	
	\subsection{Background and motivation}
	
	The classification of three-dimensional real unital associative algebras
	--- the \emph{near-trinions} --- was carried out in \cite{Shelton2026pre},
	building on the foundational work of Scheffers \cite{Scheffers1891} and the
	modern treatment of Kobayashi, Shirayanagi, Takahasi, and Tsukada \cite{KSTT2021}.
	Over $\RR$, there are exactly six isomorphism classes, organized by the
	Jacobson radical dimension $d \in \{0,1,2\}$ into three strata:
	Wedderburn--Artin determines the $d = 0$ stratum, the Peirce decomposition
	governs the $d = 1$ stratum, and local algebra analysis resolves the $d = 2$
	stratum.
	
	The present paper asks the natural sequel question: what is the analogous
	classification over a finite field? We prove that the classification holds
	over \emph{every} finite field $\Fq$, without restriction on characteristic.
	The arguments are characteristic-independent: the idempotent-lifting lemma
	(Lemma~\ref{lem:idlift}) holds in all characteristics with the single witness
	$3e^2 - 2e^3$, which reduces to $e^2$ in characteristic 2
	(Remark~\ref{rem:idliftchar2}); the squaring argument and structural analysis
	of Proposition~\ref{prop:d2} proceed identically in every characteristic.
	
	The present result is distinguished from recent work on three-dimensional
	associative algebras in four respects.
	First, the \emph{unital} hypothesis is what compresses the classification to a
	clean count of seven: Bekbaev and Rakhimov~\cite{BekbaevRakhimov2026} classify
	all (not necessarily unital) three-dimensional associative algebras over fields of
	characteristic different from 2 and 3, obtaining a substantially longer and more
	intricate list; the unital restriction is the natural sequel to the real and complex
	classification of Kobayashi et al.~\cite{KSTT2021}.
	Second, the present paper covers characteristics 2 and 3, both of which are
	excluded from~\cite{BekbaevRakhimov2026}.
	Third, the quantitative invariants --- unit-group and automorphism-group orders as
	explicit polynomials in $q$, together with the irredundancy-by-four-invariants table
	--- and the organizing formula $N_{\mathrm{ss}}(k) + 4$ are not present in the
	structure-constant lists of~\cite{BekbaevRakhimov2026}.
	Fourth, a Galois-forms audit (Section~\ref{sec:forms}) rederives the count
	by descent from $\Fqbar$: the automorphism groups of the four
	non-semisimple classes over $\Fqbar$ are the $\Fqbar$-points of smooth
	connected algebraic groups, so Lang's theorem forces a unique
	$\Fq$-form of each --- over finite fields, the additive constant $4$ of
	Corollary~\ref{cor:unified} is an instance of Lang's theorem --- while the
	\'etale class contributes $H^1(\widehat{\mathbb{Z}}, S_3)$, three forms
	matched to \textnormal{(NT$'1$)}--\textnormal{(NT$'3$)} by Frobenius cycle
	type. A mass formula accompanies the automorphism tables
	(Remark~\ref{rem:mass}).
	
	A complementary body of classical work concerns finite rings. At $q = p$,
	a three-dimensional unital $\FF_p$-algebra is precisely a unital ring of
	order $p^3$ of characteristic $p$: the prime field acts canonically, and
	every ring isomorphism between such rings is automatically $\FF_p$-linear.
	Rings of order $p^3$ are classified. Eldridge~\cite{Eldridge1968} proved
	that the unique noncommutative unital ring of order $p^3$ is $\T(\FF_p)$
	--- the $q = p$ case of the uniqueness of \textnormal{(NT$'7$)}; Gilmer
	and Mott~\cite{GilmerMott1973} enumerated the rings of order $p^3$, and
	the characteristic-$p$ stratum of the unital part of their list --- seven
	classes --- recovers the Main Theorem at $q = p$, the remaining unital
	classes having characteristic $p^2$ or $p^3$ and hence not being
	$\FF_p$-algebras; the corrected full enumeration, identity not assumed, is
	due to Antipkin and Elizarov~\cite{AntipkinElizarov1982}; and
	McDonald~\cite{McDonald1974} is the standard reference for the area.
	The $q = p$ slice of the Main Theorem is thus recoverable from the
	finite-rings literature, and the agreement of the two seven-class lists
	serves as an external verification.
	What the present paper contributes is the statement and proof for all
	prime powers $q$ in the $\Fq$-linear category --- for $q = p^n$ with
	$n \geq 2$ the order-$p^{3n}$ ring problem is vastly larger and does not
	specialize to it --- together with the uniformity in $q$ and in
	characteristic, the quantitative content of
	Sections~\ref{sec:invariants} and~\ref{sec:quant}, and the cross-field
	formula of Corollary~\ref{cor:unified}.
	
	A third point of contact is the classification of two-dimensional, not
	necessarily unital, associative algebras over an arbitrary field
	\cite{Rakhimov2024}. If a near-trinion $A$ admits an algebra homomorphism
	onto $\Fq$, its kernel $N$ is a two-dimensional associative algebra and
	$A = \Fq\cdot 1 \oplus N$ is the unitalization of $N$; this accounts for the
	six classes \textnormal{(NT$'1$)}, \textnormal{(NT$'2$)}, and
	\textnormal{(NT$'4$)}--\textnormal{(NT$'7$)}, each of which has $\Fq$ as a
	factor of $A/\Jac(A)$, and leaves out exactly the cubic field
	\textnormal{(NT$'3$)}.
	
	Small-dimensional algebras over finite fields arise naturally in several contexts.
	The group algebra $\Fq[C_3]$ of the cyclic group of order 3 is a near-trinion
	whose isomorphism class depends on $q$: it is isomorphic to (NT$'6$) $= \Fq[x]/(x^3)$
	when $\mathrm{char}(\Fq) = 3$, to (NT$'1$) $= \Fq^3$ when $\mathrm{char}(\Fq) \neq 3$
	and $3 \mid q-1$, and to (NT$'2$) $= \Fq \times \Fqsq$ when $\mathrm{char}(\Fq) \neq 3$
	and $3 \nmid q-1$.
	The case $\mathrm{char}(\Fq) = 3$ is the modular one, where $\Fq[C_3]$ is no longer
	semisimple; the other two are the ordinary semisimple case, split or non-split
	according to whether $3 \mid q - 1$.
	The six commutative near-trinions are the coordinate rings of length-three
	zero-dimensional affine $\Fq$-schemes.
	Their radicals furnish the low-dimensional nilpotent building blocks for the
	classification of finite-dimensional nilpotent algebras.
	Of the seven classes, six are of finite representation type, with indecomposable
	modules immediate from their semisimple or Nakayama structure; the exception is
	(NT$'5$), the radical-square-zero algebra
	$\Fq[\varepsilon_1,\varepsilon_2]/(\varepsilon_1,\varepsilon_2)^2$,
	whose separated quiver is the Kronecker quiver, so (NT$'5$) is of tame
	representation type \cite{ASS2006}.
	The unified formula of Corollary~\ref{cor:unified}, expressing the near-trinion count
	as $N_{\mathrm{ss}}(k) + 4$ over every field, gives a clean example
	of how the Wedderburn--Artin theory organizes the field-dependence of an algebraic
	classification problem.
	
	\begin{maintheorem}[Near-Trinion Classification over Finite Fields]
		\label{thm:main}
		Let $q$ be any prime power. Up to $\Fq$-algebra isomorphism,
		every three-dimensional unital associative $\Fq$-algebra is isomorphic to
		exactly one of:
		\begin{enumerate}[label=\textnormal{(NT$'\arabic*$)}, leftmargin=2.5cm]
			\item\label{NT1} $\Fq^3 := \Fq \times \Fq \times \Fq$;
			\item\label{NT2} $\Fq \times \Fqsq$;
			\item\label{NT3} $\Fqcu$;
			\item\label{NT4} $\Fq \times \Fq[\varepsilon]/(\varepsilon^2)$;
			\item\label{NT5} $\Fq[\varepsilon_1,\varepsilon_2]/(\varepsilon_1,\varepsilon_2)^2$;
			\item\label{NT6} $\Fq[x]/(x^3)$;
			\item\label{NT7} $\T(\Fq)$, the upper triangular $2\times 2$ matrix algebra.
		\end{enumerate}
		The list is irredundant: no two of the seven are $\Fq$-algebra isomorphic.
	\end{maintheorem}
	
	The count of seven is uniform across every prime power $q$.
	The sole structural difference from the real classification is the appearance
	of $\Fqcu$ in the semisimple stratum, a three-dimensional division algebra
	of a kind that Frobenius' theorem forbids over $\RR$; over $\Fq$ it exists, and
	Wedderburn's little theorem shows it to be the only one.
	
	\begin{remark}
		The structural content of the classification is the characteristic-independence of the
		$d = 1$ and $d = 2$ strata: the Peirce decomposition and local-algebra arguments
		are uniform across all characteristics, so the four algebras in those strata
		appear over every field. All variation across base fields lives in the $d = 0$
		stratum, and the count progression $5, 6, 7$ over $\CC$, $\RR$, $\Fq$ is
		entirely a phenomenon of the semisimple quotient; more generally,
		the formula $N_{\mathrm{ss}}(k) + 4$ holds over any field $k$, taking the
		value $\infty$ over $\mathbb{Q}$ (Corollary~\ref{cor:unified}).
	\end{remark}
	
	\subsection{Conventions}
	
	Throughout, \emph{algebra} means a finite-dimensional, associative, unital
	$\Fq$-algebra, unless otherwise noted. Isomorphism means $\Fq$-algebra
	isomorphism: an $\Fq$-linear ring isomorphism preserving the unit.
	The Jacobson radical of an algebra $A$ is denoted $\Jac(A)$, abbreviated $J$
	when the algebra is clear from context. We write $d := \dim_{\Fq} \Jac(A)$
	and $\LL(A)$ for the Loewy length, the least $n$ with $J^n = 0$.
	Peirce corners are $e_iAe_k = \{e_i a e_k : a \in A\}$ for idempotents $e_i, e_k$.
	
	\section{Preliminary Tools}\label{sec:prelim}
	
	We recall the standard results used in the classification.
	A reader familiar with the Wedderburn--Artin theorem and the Jacobson radical
	may proceed to Section~\ref{sec:d0}.
	
	\subsection{Wedderburn--Artin and Wedderburn's little theorem}
	
	\begin{theorem}[Wedderburn--Artin \cite{Wedderburn1908,Pierce1982}]
		\label{thm:WA}
		Every semisimple finite-dimensional algebra over a field $k$ is isomorphic to
		\[
		A \;\cong\; M_{n_1}(D_1) \times \cdots \times M_{n_r}(D_r),
		\]
		where each $D_i$ is a finite-dimensional division $k$-algebra.
		The decomposition is unique up to reordering.
	\end{theorem}
	
	\begin{theorem}[Wedderburn's little theorem \cite{Wedderburn1905}]
		\label{thm:WLT}
		Every finite division ring is a commutative field.
	\end{theorem}
	
	Applied together over $\Fq$: since the only finite-dimensional division $\Fq$-algebras are
	the finite field extensions $\Fq, \Fqsq, \Fqcu, \ldots$ (Theorem~\ref{thm:WLT}),
	the Wedderburn--Artin division algebras $D_i$ are all commutative fields, and the dimension
	constraint reads $\sum_{i} n_i^2 [\mathbb{F}_{q^{k_i}} : \Fq] = \sum_i n_i^2 k_i = \dim_{\Fq} A$.
	
	\subsection{Jacobson radical}
	
	For a finite-dimensional $\Fq$-algebra $A$, the Jacobson radical $\Jac(A)$
	is the intersection of all maximal left ideals of $A$, equivalently the largest
	nilpotent two-sided ideal of $A$ \cite[Ch.~4]{Pierce1982}.
	It satisfies $A/\Jac(A)$ semisimple, and $\Jac(A)^n = 0$ for some $n \geq 1$.
	
	Since $1 \in A$ is not nilpotent, $1 \notin \Jac(A)$, so $d = \dim_{\Fq} \Jac(A) \leq 2$
	for a three-dimensional algebra. The quotient $A/\Jac(A)$ has dimension $3 - d$.
	
	\subsection{Existence of irreducible polynomials}
	
	The number of monic irreducible polynomials of degree $n$ over $\Fq$ is
	$\frac{1}{n}\sum_{m \mid n} \mu(n/m)\,q^m$ \cite[Ch.~3]{LidlNiederreiter1997}.
	For $n = 2$: $(q^2-q)/2 \geq 1$ for all $q \geq 2$.
	For $n = 3$: $(q^3-q)/3 = q(q-1)(q+1)/3 \geq 2$ for all $q \geq 2$.
	Hence $\Fqsq$ and $\Fqcu$ exist over every $\Fq$; each is unique up to
	$\Fq$-algebra isomorphism, being the splitting field of $x^{q^n} - x$ over $\Fq$
	\cite[Ch.~2]{LidlNiederreiter1997}.
	
	\subsection{Idempotent lifting}\label{sec:idlift}
	
	The following lemma lifts orthogonal idempotents from the semisimple quotient
	back to $A$; it is invoked in Section~\ref{sec:d1} to establish the Peirce decomposition.
	
	\begin{lemma}[Idempotent lifting]\label{lem:idlift}
		Let $A$ be a finite-dimensional $\Fq$-algebra with $\Jac(A)^2 = 0$, and let
		$\bar{e}_1, \bar{e}_2 \in A/\Jac(A)$ be orthogonal idempotents with
		$\bar{e}_1 + \bar{e}_2 = \bar{1}$.
		Then there exist orthogonal idempotents $e_1, e_2 \in A$ with
		$e_1 + e_2 = 1$ and $e_i + \Jac(A) = \bar{e}_i$ for $i = 1,2$.
	\end{lemma}
	
	\begin{proof}
		Pick any lift $e \in A$ of $\bar{e}_1$ and set $\delta := e^2 - e \in \Jac(A)$.
		Since $\Jac(A)^2 = 0$, we have $\delta^2 = 0$.
		
		We first establish by induction that
		\begin{equation}\label{eq:enformula}
			e^n = e + \delta + (n-2)e\delta \quad \text{for all } n \geq 2.
		\end{equation}
		Base case $n = 2$: $e^2 = e + \delta$, and $(n-2) = 0$.
		Inductive step: assuming $e^n = e + \delta + (n-2)e\delta$,
		\begin{align*}
			e^{n+1} &= e \cdot e^n = e\bigl(e + \delta + (n-2)e\delta\bigr) \\
			&= e^2 + e\delta + (n-2)e^2\delta
			= (e+\delta) + e\delta + (n-2)(e+\delta)\delta \\
			&= e + \delta + (n-1)e\delta,
		\end{align*}
		where $\delta^2 = 0$ kills the $\delta^2$ term, completing the induction.
		
		Set $e_1 := 3e^2 - 2e^3$, a polynomial in $e$ with integer coefficients,
		meaningful in every characteristic.
		Applying \eqref{eq:enformula} with $n = 2$ and $n = 3$:
		\[
		e_1 = 3(e+\delta) - 2(e + \delta + e\delta) = e + \delta - 2e\delta,
		\]
		so $e_1 \equiv e \pmod{\Jac(A)}$; that is, $e_1$ lifts $\bar{e}_1$.
		Applying \eqref{eq:enformula} with $n = 4, 5, 6$:
		\begin{align*}
			e_1^2 &= (3e^2 - 2e^3)^2 = 9e^4 - 12e^5 + 4e^6 \\
			&= 9(e+\delta+2e\delta) - 12(e+\delta+3e\delta) + 4(e+\delta+4e\delta) \\
			&= (9-12+4)e + (9-12+4)\delta + (18-36+16)e\delta \\
			&= e + \delta - 2e\delta = e_1,
		\end{align*}
		so $e_1$ is idempotent.
		Setting $e_2 := 1 - e_1$ gives the required orthogonal lift of $\bar{e}_2$:
		$e_2^2 = (1-e_1)^2 = 1 - 2e_1 + e_1^2 = 1 - e_1 = e_2$, and $e_1e_2 = e_1(1-e_1) = 0$.
	\end{proof}
	
	\begin{remark}\label{rem:idliftchar2}
		No case split on the characteristic is needed: when $\mathrm{char}(\Fq) = 2$
		the witness $3e^2 - 2e^3$ reduces identically to $e^2$, the familiar
		characteristic-2 lift, and the computation above specializes to
		$(e^2)^2 = e^4 = e + \delta + 2e\delta = e + \delta = e^2$.
	\end{remark}
	
	\subsection{Peirce decomposition}
	
	Let $e_1, e_2 \in A$ be orthogonal idempotents with $e_1 + e_2 = 1$.
	The \emph{Peirce decomposition} is the direct sum of $\Fq$-subspaces
	\[
	A = e_1Ae_1 \oplus e_1Ae_2 \oplus e_2Ae_1 \oplus e_2Ae_2,
	\]
	where $e_iAe_k := \{e_i a e_k : a \in A\}$. This follows from
	$a = (e_1+e_2)a(e_1+e_2)$ and the orthogonality relations.
	The corners satisfy $e_iAe_k \cdot e_\ell Ae_m \subseteq \delta_{k\ell}\,e_iAe_m$.
	
	\section{Stratum $d = 0$: Semisimple Algebras}\label{sec:d0}
	
	\begin{proposition}\label{prop:d0}
		Let $q$ be any prime power. The semisimple three-dimensional unital
		associative $\Fq$-algebras are, up to $\Fq$-algebra isomorphism, exactly
		$\Fq^3$, $\Fq \times \Fqsq$, and $\Fqcu$.
	\end{proposition}
	
	\begin{proof}
		When $\Jac(A) = 0$, Theorems~\ref{thm:WA} and~\ref{thm:WLT} give
		$A \cong \prod_{i=1}^r M_{n_i}(\mathbb{F}_{q^{k_i}})$
		with $\sum_i n_i^2 k_i = 3$.
		The solutions with all $n_i, k_i \geq 1$ are:
		\begin{enumerate}[label=\textup{(\arabic*)}]
			\item $1+1+1$: three factors $\Fq$, giving $\Fq^3$.
			\item $1+2$: factors $\Fq$ and $\Fqsq$, giving $\Fq \times \Fqsq$.
			\item $3$: a single factor $\Fqcu$, giving $\Fqcu$.
		\end{enumerate}
		No other solution exists: any $n_i \geq 2$ contributes $n_i^2 \geq 4 > 3$,
		and $k_i \geq 4$ alone exceeds 3.
		Each algebra in the list is semisimple (a product of fields) and
		three-dimensional over $\Fq$.
	\end{proof}
	
	\begin{remark}
		The algebra $\Fqcu$ has no counterpart over $\RR$: Frobenius' theorem
		\cite{Frobenius1878} forbids three-dimensional real division algebras,
		while over $\Fq$ an irreducible cubic exists and Theorem~\ref{thm:WLT} shows
		that $\Fqcu$ is the only three-dimensional division algebra.
		This is the sole source of the count increase from six to seven.
	\end{remark}
	
	\begin{example}[$q = 3$]\label{ex:d0q3}
		The polynomial $f(x) = x^3 + 2x + 1$ is irreducible over $\FF_3$
		(it has no roots: $f(0) = 1$, $f(1) = 1+2+1 = 4 \equiv 1$,
		$f(2) = 8+4+1 = 13 \equiv 1$; all nonzero, so no root in $\FF_3$).
		Hence $\FF_{27} \cong \FF_3[\alpha]/(\alpha^3 + 2\alpha + 1)$.
		
		For $\Fqsq$: since $3 \equiv 3 \pmod 4$, $-1$ is a non-square mod 3
		($1^2 \equiv 1$, $2^2 \equiv 1$; neither is $\equiv -1 \equiv 2$).
		Hence $y^2 + 1$ is irreducible over $\FF_3$ and $\FF_9 \cong \FF_3[y]/(y^2+1)$.
	\end{example}
	
	\section{Stratum $d = 1$: Peirce Decomposition}\label{sec:d1}
	
	\subsection{Setup and case analysis}
	
	When $d = 1$, the quotient $A/\Jac(A)$ is a two-dimensional semisimple
	$\Fq$-algebra, hence isomorphic to $\Fq \times \Fq$ or $\Fqsq$
	(the only two-dimensional semisimple $\Fq$-algebras, by Theorems~\ref{thm:WA}
	and~\ref{thm:WLT}).
	Since $\Jac(A)$ is one-dimensional and nilpotent, $\Jac(A)^2 = 0$.
	
	\begin{proposition}\label{prop:d1}
		Let $q$ be any prime power and $A$ a three-dimensional unital associative
		$\Fq$-algebra with $\dim_{\Fq} \Jac(A) = 1$.
		Then $A \cong \Fq \times \Fq[\varepsilon]/(\varepsilon^2)$ \textnormal{(NT$'4$)} or
		$A \cong \T(\Fq)$ \textnormal{(NT$'7$)}.
	\end{proposition}
	
	\begin{proof}
		The subcase $A/\Jac(A) \cong \Fqsq$ is impossible by
		Proposition~\ref{prop:Fqsqimp} below, whose proof is independent of the
		present one, so $A/\Jac(A) \cong \Fq \times \Fq$.
		Lift the orthogonal idempotents $\bar{e}_1 = (1,0)$, $\bar{e}_2 = (0,1)$
		of $\Fq \times \Fq$ to orthogonal idempotents $e_1, e_2 \in A$ with
		$e_1 + e_2 = 1$, using Lemma~\ref{lem:idlift} (valid since $\Jac(A)^2 = 0$).
		
		Let $j$ generate $\Jac(A) = \Fq j$; then $j^2 \in \Jac(A)^2 = 0$.
		Applying the Peirce decomposition to $j$:
		$j = e_1je_1 + e_1je_2 + e_2je_1 + e_2je_2$.
		Since $J = \Jac(A)$ is a two-sided ideal, it inherits the Peirce decomposition
		$J = \bigoplus_{i,k} e_i J e_k$, and each corner $e_iJe_k$ is a subspace of
		the corresponding $e_iAe_k$.
		As the four corners $e_iAe_k$ are linearly independent and $\dim_{\Fq} J = 1$,
		exactly one summand $e_iJe_k$ is nonzero (one-dimensional) and the rest vanish;
		hence $j$ lies entirely in a single Peirce corner.
		
		\medskip
		\textbf{Case (a): $j \in e_1Ae_1$.}
		Then $e_1j = je_1 = j$ and $e_2j = je_2 = 0$.
		Since $e_1Ae_1$ contains both $e_1$ and $j$, $\dim_{\Fq} e_1Ae_1 \geq 2$;
		and $e_2Ae_2$ contains $e_2$, so $\dim_{\Fq} e_2Ae_2 \geq 1$.
		The Peirce decomposition gives $\dim_{\Fq} e_1Ae_1 + \dim_{\Fq} e_1Ae_2
		+ \dim_{\Fq} e_2Ae_1 + \dim_{\Fq} e_2Ae_2 = 3$; with the first summand
		$\geq 2$ and the fourth $\geq 1$, the middle two must each vanish.
		The algebra therefore decomposes as a direct product:
		since $e_1Ae_2 = e_2Ae_1 = 0$, there are no cross-multiplications between
		the two diagonal corners, so $e_1Ae_1$ and $e_2Ae_2$ are two-sided ideals
		generating $A$ with $A = e_1Ae_1 \oplus e_2Ae_2$ as algebras.
		Hence $A \cong e_1Ae_1 \times e_2Ae_2 \cong \Fq[\varepsilon]/(\varepsilon^2) \times \Fq$.
		
		\textbf{Case (a'): $j \in e_2Ae_2$.}
		By symmetry (swapping $e_1 \leftrightarrow e_2$), we obtain
		$A \cong \Fq \times \Fq[\varepsilon]/(\varepsilon^2)$, isomorphic to Case (a)
		via the coordinate swap $(x,y) \mapsto (y,x)$.
		
		Both cases yield \textnormal{(NT$'4$)}.
		
		\medskip
		\textbf{Case (b): $j \in e_1Ae_2$.}
		Then $e_1j = j$, $je_2 = j$, $e_2j = 0$, $je_1 = 0$.
		Verify: $j^2 = (e_1je_2)(e_1je_2) = e_1j(e_2e_1)je_2 = 0$.
		Now $e_1Ae_1$ contains $e_1$ and $e_1Ae_2$ contains $j$ and $e_2Ae_2$ contains $e_2$,
		giving $\dim_{\Fq} e_1Ae_1 \geq 1$, $\dim_{\Fq} e_1Ae_2 \geq 1$,
		$\dim_{\Fq} e_2Ae_2 \geq 1$.
		Since the four dimensions sum to 3 with three of them at least 1, the remaining
		corner satisfies $\dim_{\Fq} e_2Ae_1 = 0$.
		The dimension vector is $(1,1,0,1)$ and the multiplication on $\{e_1,e_2,j\}$:
		\[
		e_i^2 = e_i,\quad e_1e_2 = e_2e_1 = 0,\quad e_1j = j,\quad je_2 = j,\quad
		e_2j = je_1 = j^2 = 0.
		\]
		Under $e_1 \mapsto e_{11}$, $e_2 \mapsto e_{22}$, $j \mapsto e_{12}$, this is $\T(\Fq)$.
		
		\textbf{Case (b'): $j \in e_2Ae_1$.}
		Set $f_1 := e_2$ and $f_2 := e_1$. Then $f_1, f_2$ are orthogonal idempotents
		with $f_1 + f_2 = 1$ and $j \in f_1Af_2$, so Case (b) applies verbatim with
		$(f_1, f_2)$ in place of $(e_1, e_2)$: the multiplication table on
		$\{f_1, f_2, j\}$ is that of Case (b), and $A \cong \T(\Fq)$.
		
		Both cases yield \textnormal{(NT$'7$)}.
	\end{proof}
	
	\subsection{Impossibility of $A/\Jac(A) \cong \Fqsq$}
	
	\begin{proposition}\label{prop:Fqsqimp}
		No three-dimensional unital associative $\Fq$-algebra $A$ has
		$\dim_{\Fq} \Jac(A) = 1$ and $A/\Jac(A) \cong \Fqsq$.
	\end{proposition}
	
	\begin{proof}
		Suppose such $A$ exists. Since $\Jac(A)$ is nilpotent and one-dimensional,
		$\Jac(A)^2 = 0$.
		The left $A$-module structure on $\Jac(A)$ factors through $A/\Jac(A) \cong \Fqsq$,
		making $\Jac(A)$ a left $\Fqsq$-module.
		Every left $\Fqsq$-module is a direct sum of copies of $\Fqsq$ (since $\Fqsq$ is a field),
		so $\dim_{\Fq} \Jac(A)$ is divisible by $[\Fqsq:\Fq] = 2$.
		But $\dim_{\Fq} \Jac(A) = 1$, a contradiction.
	\end{proof}
	
	\section{Stratum $d = 2$: Local Algebras}\label{sec:d2}
	
	When $d = 2$, the quotient $A/\Jac(A)$ is one-dimensional and semisimple,
	hence $A/\Jac(A) \cong \Fq$. The algebra $A$ is local with two-dimensional
	nil radical $J = \Jac(A)$.
	Since $J$ is nilpotent and $J^2 \subsetneq J$, either $J^2 = 0$ or
	$\dim_{\Fq} J^2 = 1$.
	
	\begin{proposition}\label{prop:d2}
		Let $q$ be any prime power and $A$ a three-dimensional unital associative
		$\Fq$-algebra with $\dim_{\Fq} \Jac(A) = 2$. Then:
		\begin{enumerate}[label=\textup{(\roman*)}]
			\item If $J^2 = 0$, then
			$A \cong \Fq[\varepsilon_1,\varepsilon_2]/(\varepsilon_1,\varepsilon_2)^2$
			\textnormal{(NT$'5$)}.
			\item If $J^2 \neq 0$, then $A \cong \Fq[x]/(x^3)$ \textnormal{(NT$'6$)}.
		\end{enumerate}
	\end{proposition}
	
	\begin{proof}
		\textbf{Case (i): $J^2 = 0$.}
		Pick any basis $\{\varepsilon_1, \varepsilon_2\}$ of $J$.
		Since $J^2 = 0$, all products $\varepsilon_i\varepsilon_j = 0$.
		The algebra is commutative (all products in $J$ vanish and $1$ is central).
		Hence $A \cong \Fq[\varepsilon_1,\varepsilon_2]/(\varepsilon_1,\varepsilon_2)^2$.
		
		\textit{Uniqueness.}
		Any two bases of $J$ differ by an element $\phi \in \GL_2(\Fq)$.
		Since $J^2 = 0$, any product $xy$ with $x, y \in J$ satisfies
		$\phi(xy) = \phi(0) = 0 = \phi(x)\phi(y)$,
		so $\phi$ (extended by $1 \mapsto 1$) is an $\Fq$-algebra homomorphism;
		it is an automorphism since it is $\Fq$-linear and bijective.
		Hence the isomorphism class is basis-independent.
		
		\medskip
		\textbf{Case (ii): $J^2 \neq 0$.}
		
		\textit{Preliminaries: $J^3 = 0$ and dimension.}
		Since $J$ is nilpotent, the chain $J \supseteq J^2 \supseteq J^3 \supseteq \cdots$ is
		non-increasing and eventually zero.
		The chain is in fact strictly descending until it reaches zero: if
		$J^k = J^{k+1}$ for some $k$, then $J^k = J \cdot J^k$, hence by induction
		$J^k = J^m \cdot J^k$ for every $m \geq 1$, and taking $m$ with $J^m = 0$ gives
		$J^k = 0$; see \cite[Ch.~4]{Pierce1982}.
		Since $\dim_{\Fq} J = 2$, the descending chain $J \supsetneq J^2 \supsetneq J^3 \supsetneq \cdots$
		can have at most two strict inclusions, forcing $J^3 = 0$.
		
		\textit{Claim: there exists $x \in J$ with $x^2 \neq 0$.}
		
		Suppose for contradiction that $x^2 = 0$ for every $x \in J$.
		Pick a basis $\{u, v\}$ for $J$.
		By assumption $u^2 = v^2 = 0$.
		Since $J^2 \neq 0$, some product in $J$ is nonzero; the only products among
		basis elements are $uv$ and $vu$, so at least one is nonzero.
		After relabeling $u \leftrightarrow v$ if necessary, assume $uv \neq 0$.
		Since $\dim_{\Fq} J^2 = 1$, we have $J^2 = \Fq(uv)$ and $vu$ is proportional to $uv$.
		
		Write $uv = \alpha u + \beta v$ for some $\alpha, \beta \in \Fq$.
		From $u(uv) = u^2 v = 0$ and $u(\alpha u + \beta v) = \alpha u^2 + \beta(uv) = \beta(uv)$,
		we get $\beta(uv) = 0$; since $uv \neq 0$, $\beta = 0$.
		Symmetrically, $(uv)v = uv^2 = 0$ and $(\alpha u)v = \alpha(uv)$,
		giving $\alpha(uv) = 0$, hence $\alpha = 0$.
		Thus $uv = 0$, contradicting $J^2 \neq 0$.
		This proves the claim.
		
		\textit{Structure from the generator.}
		Pick $x \in J$ with $x^2 \neq 0$.
		Then $x^2 \in J^2$ and $x^2 \neq 0$, so $\Fq x^2 = J^2$ (since $\dim_{\Fq} J^2 = 1$).
		Since $x \notin J^2$ (for if $x \in J^2$ then $x^2 \in J^4 = (J^3)J = 0$,
		contradicting $x^2 \neq 0$), the elements $x, x^2$ are linearly independent and
		form a basis for $J$.
		
		Since $x^3 \in J^3 = 0$, we have $x^3 = 0$.
		Hence $A = \Fq \cdot 1 \oplus \Fq x \oplus \Fq x^2$ with $x^3 = 0$,
		giving $A \cong \Fq[x]/(x^3)$.
		
		\textit{Uniqueness.}
		Any two valid generators $x, x' \in J$ with $x^2, x'^2 \neq 0$ yield isomorphic algebras.
		Both $x$ and $x'$ define surjective $\Fq$-algebra maps $\Fq[T]/(T^3) \to A$
		via $T \mapsto x$ and $T \mapsto x'$ respectively; each is an isomorphism by
		dimension count. Hence $A \cong \Fq[T]/(T^3)$ regardless of which generator was chosen.
	\end{proof}
	
	\begin{remark}[Unitalization]\label{rem:unitalization}
		Proposition~\ref{prop:d2} is equivalent to the classification of
		two-dimensional nilpotent associative algebras: $A \mapsto \Jac(A)$ and the
		unitalization $N \mapsto \Fq \cdot 1 \oplus N$ are mutually inverse, and the
		two nilpotent classes ($N^2 = 0$, and $N$ spanned by $x, x^2$ with $x^3 = 0$)
		are classical over any field \cite{KrusePrice1969,deGraaf2018}, in agreement
		with the field-independence of the $d = 2$ stratum.
	\end{remark}
	
	\section{Multiplication Tables}\label{sec:multtables}
	
	We record for each near-trinion a multiplication table on a chosen
	$\Fq$-basis $\{v_1, v_2, v_3\}$. Entries $v_i \cdot v_j$ are read
	from row $i$, column $j$; all other products follow by $\Fq$-bilinearity
	and the unit axiom.
	
	\subsection{\textnormal{(NT$'1$)}: $A = \Fq^3$}
	
	Basis $\{e_1, e_2, e_3\}$ with $e_i e_j = \delta_{ij} e_i$.
	The table is diagonal; all off-diagonal products are zero.
	
	\subsection{\textnormal{(NT$'2$)}: $A = \Fq \times \Fqsq$}
	
	Fix an irreducible quadratic $f(y) = y^2 + sy + r \in \Fq[y]$.
	Let $\alpha$ be a root of $f$ in $\Fqsq$.
	Basis $\{e_1, e_2, \alpha\}$ where $e_1 = (1,0)$, $e_2 = (0,1)$,
	$\alpha = (0,\alpha)$:
	
	\begin{center}
		\renewcommand{\arraystretch}{1.3}
		\begin{tabular}{c|ccc}
			$\cdot$ & $e_1$ & $e_2$ & $\alpha$ \\\hline
			$e_1$    & $e_1$ & $0$      & $0$ \\
			$e_2$    & $0$   & $e_2$    & $\alpha$ \\
			$\alpha$ & $0$   & $\alpha$ & $-r e_2 - s\alpha$ \\
		\end{tabular}
	\end{center}
	
	The entry $\alpha^2 = -r e_2 - s\alpha$ comes from the defining relation
	$f(\alpha) = 0$, i.e., $\alpha^2 = -r - s\alpha$ (the scalar $-r$ acting as $-r\,e_2$,
	the unit of the $\Fqsq$ factor).
	The isomorphism class is independent of the choice of irreducible quadratic $f$,
	since $\Fqsq$ is unique up to $\Fq$-algebra isomorphism.
	
	\begin{example}[$q = 3$ and $q = 5$: $A = \Fq \times \Fqsq$]\label{ex:NT2q3}
		Use $f(y) = y^2 + 1$ over $\FF_3$ (irreducible since $-1 \equiv 2$ is a
		non-square mod 3; see Example~\ref{ex:d0q3}). Then $s = 0$, $r = 1$, and
		$\alpha^2 = -e_2$.
		\begin{center}
			\renewcommand{\arraystretch}{1.3}
			\begin{tabular}{c|ccc}
				$\cdot$ & $e_1$ & $e_2$ & $\alpha$ \\\hline
				$e_1$    & $e_1$ & $0$      & $0$ \\
				$e_2$    & $0$   & $e_2$    & $\alpha$ \\
				$\alpha$ & $0$   & $\alpha$ & $-e_2$ \\
			\end{tabular}
		\end{center}
		For $q = 5$ ($5 \equiv 1 \pmod 4$, so $y^2+1 = (y-2)(y-3)$ is reducible):
		use $f(y) = y^2 - 2$ (since 2 is a non-square mod 5; the squares are $\{1,4\}$),
		giving $\alpha^2 = 2e_2$.
	\end{example}
	
	\subsection{\textnormal{(NT$'3$)}: $A = \Fqcu$}
	
	Fix an irreducible cubic $f(x) = x^3 + a_2x^2 + a_1x + a_0 \in \Fq[x]$.
	Let $\alpha$ be a root of $f$ in $\Fqcu$; then $\{1, \alpha, \alpha^2\}$ is an $\Fq$-basis
	and $\alpha^3 = -a_0 - a_1\alpha - a_2\alpha^2$. The table entry $\alpha^2 \cdot \alpha^2 = \alpha^4$:
	\[
	\alpha^4 = \alpha \cdot \alpha^3 = \alpha(-a_0 - a_1\alpha - a_2\alpha^2)
	= -a_0\alpha - a_1\alpha^2 - a_2\alpha^3
	= a_2a_0 + (a_2a_1 - a_0)\alpha + (a_2^2 - a_1)\alpha^2.
	\]
	
	\begin{center}
		\renewcommand{\arraystretch}{1.3}
		\begin{tabular}{c|ccc}
			$\cdot$ & $1$ & $\alpha$ & $\alpha^2$ \\\hline
			$1$         & $1$        & $\alpha$   & $\alpha^2$ \\
			$\alpha$    & $\alpha$   & $\alpha^2$ & $-a_0 - a_1\alpha - a_2\alpha^2$ \\
			$\alpha^2$  & $\alpha^2$ & $-a_0 - a_1\alpha - a_2\alpha^2$
			& $a_2a_0 + (a_2a_1-a_0)\alpha + (a_2^2-a_1)\alpha^2$ \\
		\end{tabular}
	\end{center}
	
	\begin{example}[$q = 3$: $A = \FF_{27}$]\label{ex:NT3q3}
		Use $f(x) = x^3 + 2x + 1$ over $\FF_3$ (irreducible, cf.\ Example~\ref{ex:d0q3}),
		so $a_2 = 0$, $a_1 = 2$, $a_0 = 1$.
		Then $\alpha^3 = -1 - 2\alpha = 2 + \alpha$ (in $\FF_3$),
		and $\alpha^4 = 0 + (0 - 1)\alpha + (0 - 2)\alpha^2 = 2\alpha + \alpha^2$ (in $\FF_3$).
		\begin{center}
			\renewcommand{\arraystretch}{1.3}
			\begin{tabular}{c|ccc}
				$\cdot$ & $1$ & $\alpha$ & $\alpha^2$ \\\hline
				$1$         & $1$        & $\alpha$   & $\alpha^2$ \\
				$\alpha$    & $\alpha$   & $\alpha^2$ & $2 + \alpha$ \\
				$\alpha^2$  & $\alpha^2$ & $2 + \alpha$ & $2\alpha + \alpha^2$ \\
			\end{tabular}
		\end{center}
		(All coefficients in $\FF_3$.)
	\end{example}
	
	\subsection{\textnormal{(NT$'4$)}: $A = \Fq \times \Fq[\varepsilon]/(\varepsilon^2)$}
	
	Basis $\{e_1, e_2, j\}$ with $e_1 = (1,0)$, $e_2 = (0,1)$, $j = (0,\bar\varepsilon)$:
	\begin{center}
		\renewcommand{\arraystretch}{1.3}
		\begin{tabular}{c|ccc}
			$\cdot$ & $e_1$ & $e_2$ & $j$ \\\hline
			$e_1$ & $e_1$ & $0$   & $0$ \\
			$e_2$ & $0$   & $e_2$ & $j$ \\
			$j$   & $0$   & $j$   & $0$ \\
		\end{tabular}
	\end{center}
	Here $j$ lies in the diagonal Peirce corner $e_2Ae_2$, confirming Case (a$'$)
	of Proposition~\ref{prop:d1}.
	
	\subsection{\textnormal{(NT$'5$)}: $A = \Fq[\varepsilon_1,\varepsilon_2]/(\varepsilon_1,\varepsilon_2)^2$}
	
	Basis $\{1, \varepsilon_1, \varepsilon_2\}$: the unit acts as identity; all products
	of $\varepsilon_i$ are zero.
	\begin{center}
		\renewcommand{\arraystretch}{1.3}
		\begin{tabular}{c|ccc}
			$\cdot$ & $1$ & $\varepsilon_1$ & $\varepsilon_2$ \\\hline
			$1$          & $1$          & $\varepsilon_1$ & $\varepsilon_2$ \\
			$\varepsilon_1$ & $\varepsilon_1$ & $0$          & $0$ \\
			$\varepsilon_2$ & $\varepsilon_2$ & $0$          & $0$ \\
		\end{tabular}
	\end{center}
	
	\subsection{\textnormal{(NT$'6$)}: $A = \Fq[x]/(x^3)$}
	
	Basis $\{1, \bar{x}, \bar{x}^2\}$:
	\begin{center}
		\renewcommand{\arraystretch}{1.3}
		\begin{tabular}{c|ccc}
			$\cdot$ & $1$ & $\bar{x}$ & $\bar{x}^2$ \\\hline
			$1$         & $1$        & $\bar{x}$   & $\bar{x}^2$ \\
			$\bar{x}$   & $\bar{x}$  & $\bar{x}^2$ & $0$ \\
			$\bar{x}^2$ & $\bar{x}^2$ & $0$        & $0$ \\
		\end{tabular}
	\end{center}
	The radical satisfies $\Jac(A)^2 = \Fq\bar{x}^2 \neq 0$, distinguishing
	(NT$'6$) from (NT$'5$).
	
	\subsection{\textnormal{(NT$'7$)}: $A = \T(\Fq)$}
	
	Basis $\{e_{11}, e_{22}, e_{12}\}$ with $e_{11} + e_{22} = 1_A$:
	\begin{center}
		\renewcommand{\arraystretch}{1.3}
		\begin{tabular}{c|ccc}
			$\cdot$ & $e_{11}$ & $e_{22}$ & $e_{12}$ \\\hline
			$e_{11}$ & $e_{11}$ & $0$      & $e_{12}$ \\
			$e_{22}$ & $0$      & $e_{22}$ & $0$ \\
			$e_{12}$ & $0$      & $e_{12}$ & $0$ \\
		\end{tabular}
	\end{center}
	Note $e_{11} \cdot e_{12} = e_{12}$ but $e_{12} \cdot e_{11} = 0$:
	this is the unique non-commutative near-trinion.
	The radical generator $e_{12}$ lies in the off-diagonal corner $e_{11}Ae_{22}$,
	confirming Case (b) of Proposition~\ref{prop:d1}.
	
	\section{Invariants and Irredundancy}\label{sec:invariants}
	
	The seven near-trinions are distinguished by four invariants:
	$d = \dim_{\Fq}\Jac(A)$; whether $\Jac(A)^2$ vanishes; commutativity;
	and the number of summands in a decomposition of $1$ into primitive orthogonal
	idempotents (equivalently, the number of indecomposable direct summands of $A$
	as a right $A$-module); the count is independent of the chosen decomposition
	by the Krull--Schmidt theorem \cite[\S 19]{Lam2001}, hence an isomorphism
	invariant.
	These are recorded in Table~\ref{tab:invariants}; the unit-group and
	automorphism-group orders appear in Table~\ref{tab:quant}.
	
	\begin{table}[ht]
		\centering
		\caption{Qualitative invariants of the seven near-trinions.
			Abbreviations: $d = \dim_{\Fq}\Jac(A)$;
			N/A = not applicable ($\Jac(A) = 0$); Prim.\ = number of summands in
			a decomposition of $1$ into primitive orthogonal idempotents; $\LL$ = Loewy length.}
		\label{tab:invariants}
		\renewcommand{\arraystretch}{1.4}
		\begin{tabular}{lccccc}
			\toprule
			Algebra & $d$ & $\Jac(A)^2{=}0$? & Comm.? & Prim. & $\LL$ \\
			\midrule
			(NT$'1$) $\Fq^3$        & 0 & N/A & Yes & 3 & 1 \\
			(NT$'2$) $\Fq\times\Fqsq$ & 0 & N/A & Yes & 2 & 1 \\
			(NT$'3$) $\Fqcu$         & 0 & N/A & Yes & 1 & 1 \\
			(NT$'4$) $\Fq\times\Fq[\varepsilon]/(\varepsilon^2)$ & 1 & Yes & Yes & 2 & 2 \\
			(NT$'5$) $\Fq[\varepsilon_1,\varepsilon_2]/(\varepsilon_1,\varepsilon_2)^2$ & 2 & Yes & Yes & 1 & 2 \\
			(NT$'6$) $\Fq[x]/(x^3)$ & 2 & No  & Yes & 1 & 3 \\
			(NT$'7$) $\T(\Fq)$       & 1 & Yes & No  & 2 & 2 \\
			\bottomrule
		\end{tabular}
	\end{table}
	
	\begin{table}[ht]
		\centering
		\caption{Quantitative invariants of the seven near-trinions as polynomials in $q$.}
		\label{tab:quant}
		\renewcommand{\arraystretch}{1.4}
		\begin{tabular}{lcc}
			\toprule
			Algebra & $|A^\times|$ & $|\Aut_{\Fq}(A)|$ \\
			\midrule
			(NT$'1$) $\Fq^3$        & $(q-1)^3$       & $6$ \\
			(NT$'2$) $\Fq\times\Fqsq$ & $(q-1)(q^2-1)$  & $2$ \\
			(NT$'3$) $\Fqcu$         & $q^3-1$         & $3$ \\
			(NT$'4$) $\Fq\times\Fq[\varepsilon]/(\varepsilon^2)$ & $q(q-1)^2$      & $q-1$ \\
			(NT$'5$) $\Fq[\varepsilon_1,\varepsilon_2]/(\varepsilon_1,\varepsilon_2)^2$ & $(q-1)q^2$      & $q(q-1)^2(q+1)$ \\
			(NT$'6$) $\Fq[x]/(x^3)$ & $(q-1)q^2$      & $q(q-1)$ \\
			(NT$'7$) $\T(\Fq)$       & $q(q-1)^2$      & $q(q-1)$ \\
			\bottomrule
		\end{tabular}
	\end{table}
	
	\begin{remark}[Collisions in Tables~\ref{tab:invariants} and~\ref{tab:quant}]
		Three coincidences hold identically in $q$ in Table~\ref{tab:quant}, two among
		the unit-group orders and one among the automorphism-group orders:
		(NT$'4$) and (NT$'7$) both have $|A^\times| = q(q-1)^2$, separated by commutativity;
		(NT$'5$) and (NT$'6$) both have $|A^\times| = (q-1)q^2$, separated by $\Jac(A)^2 = 0$;
		(NT$'6$) and (NT$'7$) both have $|\Aut| = q(q-1)$, separated by $d$.
		The three invariants Loewy length, commutativity, and primitive idempotent count
		already separate all seven classes, and none of the three can be dropped
		(dropping the Loewy length collapses (NT$'5$) into (NT$'6$);
		dropping commutativity collapses (NT$'4$) into (NT$'7$); dropping the primitive
		idempotent count collapses (NT$'1$), (NT$'2$), (NT$'3$) into a single class).
		The three-valued column ``$\Jac(A)^2{=}0$?'' of Table~\ref{tab:invariants} carries
		the same information as the Loewy length (N/A, Yes, No correspond to
		$\LL(A) = 1, 2, 3$); read as a genuine yes/no invariant it would not suffice,
		since $\Jac(A)^2 = 0$ holds trivially when $\Jac(A) = 0$, and then (NT$'2$) and
		(NT$'4$) would agree in all three entries, as would (NT$'3$) and (NT$'5$).
		The radical dimension $d$ is included in Table~\ref{tab:invariants} as the primary
		organizing invariant of the stratification, but is redundant given these three.
		The Loewy-length values $\LL(A)$ in Table~\ref{tab:invariants} are immediate from the structure:
		$\LL(A) = 1$ for the three semisimple algebras (where $J = 0$, so $J^1 = 0$);
		$\LL(A) = 2$ for (NT$'4$), (NT$'5$), (NT$'7$) (where $J \neq 0$ but $J^2 = 0$);
		and $\LL(A) = 3$ for (NT$'6$) alone, where $J^2 \neq 0$ and $J^3 = 0$.
	\end{remark}
	
	\begin{proposition}[Irredundancy]\label{prop:irred}
		No two of the seven near-trinions \textnormal{(NT$'1$)}--\textnormal{(NT$'7$)}
		are $\Fq$-algebra isomorphic.
	\end{proposition}
	
	\begin{proof}
		We verify the $\binom{7}{2} = 21$ pairs. By $\Fq$-algebra isomorphism invariance
		of all four invariants, it suffices to check them against Table~\ref{tab:invariants}.
		
		\textit{Pairs within $d = 0$ (three pairs):}
		NT$'1$, NT$'2$, NT$'3$ have primitive idempotent counts $3, 2, 1$; all distinct.
		
		\textit{Pairs across $d = 0$ and $d = 1$ or $d = 2$ (twelve pairs):}
		All separated by $d$.
		
		\textit{Pair within $d = 1$ (one pair):}
		NT$'4$ vs.\ NT$'7$: NT$'4$ is commutative, NT$'7$ is not
		(since $e_{11}e_{12} \neq e_{12}e_{11}$ in $\T(\Fq)$).
		
		\textit{Pair within $d = 2$ (one pair):}
		NT$'5$ vs.\ NT$'6$: NT$'5$ has $\Jac(A)^2 = 0$, NT$'6$ has $\Jac(A)^2 \neq 0$.
		
		\textit{Pairs between $d = 1$ and $d = 2$ (four pairs):}
		All separated by $d$.
		
		All 21 pairs are separated.
	\end{proof}
	
	\begin{proof}[Proof of Main Theorem~\ref{thm:main}]
		The theorem follows from Propositions~\ref{prop:d0},
		\ref{prop:d1}, \ref{prop:Fqsqimp}, \ref{prop:d2}, and~\ref{prop:irred}:
		the stratification by $d \in \{0,1,2\}$ is exhaustive ($d = 3$ is impossible
		since $1 \in A$ is not nilpotent), each stratum yields exactly the claimed
		isomorphism classes, and the seven classes are pairwise non-isomorphic.
	\end{proof}
	
	\begin{remark}[Opposite algebras]\label{rem:opposite}
		Every near-trinion over $\Fq$ is isomorphic to its opposite algebra:
		six of the seven are commutative, and for the seventh the anti-transpose
		$M \mapsto PM^{\mathsf{T}}P$, where $P = \begin{psmallmatrix} 0 & 1 \\ 1 & 0 \end{psmallmatrix}$,
		reverses products while preserving upper-triangularity, hence is an
		anti-automorphism of $\T(\Fq)$, giving $\T(\Fq) \cong \T(\Fq)^{\mathrm{op}}$.
		Over $\Fq$, as over $\RR$, dimension four is therefore the threshold for
		$A \not\cong A^{\mathrm{op}}$: in dimensions one and two every unital
		algebra is commutative (a two-dimensional unital algebra is $\Fq[x]/(f)$
		for a quadratic $f$), dimension three is settled above, and dimension
		four is attained.
		For a witness, let $A$ have basis $\{e_1, e_2, \ell, a\}$ with
		$e_1, e_2$ orthogonal idempotents summing to $1$, $\ell \in e_1Ae_1$,
		$a \in e_1Ae_2$, and all products among $\ell, a$ equal to zero
		(equivalently, $A$ is the path algebra of the quiver with a loop at
		vertex $1$ and an arrow $1 \to 2$, modulo the square of the arrow
		ideal). Then
		$\Jac(A) = \Fq \ell \oplus \Fq a$ with $\Jac(A)^2 = 0$, and the Gabriel
		quiver of $A$ has a loop at one vertex and a single arrow incident to it;
		the quiver of $A^{\mathrm{op}}$ reverses that arrow, and no quiver
		isomorphism exists, since the loop distinguishes the vertices. As the
		Gabriel quiver is an isomorphism invariant and the quiver of
		$A^{\mathrm{op}}$ is the opposite quiver \cite{ASS2006},
		$A \not\cong A^{\mathrm{op}}$, over every $\Fq$.
	\end{remark}
	
	\section{Quantitative Invariants}\label{sec:quant}
	
	We now compute the entries of Table~\ref{tab:quant} in full.
	
	\subsection{Unit-group orders}
	
	In a finite Artinian ring, an element is a unit if and only if its image in
	$A/\Jac(A)$ is a unit \cite[Ch.~4]{Pierce1982}.
	For the semisimple algebras (NT$'1$)--(NT$'3$) this reduces to each field component
	being nonzero; for the local algebras (NT$'5$), (NT$'6$) where $A/\Jac(A) \cong \Fq$,
	the criterion reduces to the $\Fq$-component of $a$ being nonzero;
	the remaining cases (NT$'4$) and (NT$'7$), whose semisimple quotients split as
	$\Fq \times \Fq$, are handled componentwise in the proof below.
	
	\begin{proposition}\label{prop:units}
		The unit-group orders of the seven near-trinions are as given in
		Table~\ref{tab:quant}.
	\end{proposition}
	
	\begin{proof}
		\textbf{(NT$'1$)} $A^\times = (\Fq^\times)^3$; $|A^\times| = (q-1)^3$.
		
		\textbf{(NT$'2$)} $A^\times = \Fq^\times \times \Fqsq^\times$;
		$|A^\times| = (q-1)(q^2-1) = (q-1)^2(q+1)$.
		
		\textbf{(NT$'3$)} $A = \Fqcu$ is a field; $|A^\times| = q^3 - 1 = (q-1)(q^2+q+1)$.
		
		\textbf{(NT$'4$)} $A = \Fq \times \Fq[\varepsilon]/(\varepsilon^2)$.
		An element $(a, b+c\bar\varepsilon) \in A$ is a unit iff $a \neq 0$ and $b \neq 0$.
		The pair $(a, b)$ ranges over $\Fq^\times \times \Fq^\times$, and $c$ is free.
		$|A^\times| = (q-1)(q-1)q = q(q-1)^2$.
		
		\textbf{(NT$'5$)} $A = \Fq[\varepsilon_1,\varepsilon_2]/(\varepsilon_1,\varepsilon_2)^2$
		is local; $a_0 + a_1\varepsilon_1 + a_2\varepsilon_2$ is a unit iff $a_0 \neq 0$.
		$|A^\times| = (q-1)q^2$.
		
		\textbf{(NT$'6$)} $A = \Fq[x]/(x^3)$ is local; $a_0 + a_1\bar x + a_2\bar x^2$
		is a unit iff $a_0 \neq 0$. $|A^\times| = (q-1)q^2$.
		
		\textbf{(NT$'7$)} $A = \T(\Fq)$; $ae_{11} + ce_{22} + be_{12}$ is a unit iff
		$a \neq 0$ and $c \neq 0$, with $b$ free.
		$|A^\times| = (q-1)^2 q = q(q-1)^2$.
	\end{proof}
	
	\begin{remark}
		The unit group of $\T(\Fq)$ is isomorphic to the Borel subgroup of $\GL_2(\Fq)$:
		$A^\times = \left\{\begin{pmatrix} a & b \\ 0 & c \end{pmatrix} : a, c \in \Fq^\times, b \in \Fq\right\}$.
	\end{remark}
	
	\subsection{Automorphism groups}
	
	\begin{proposition}\label{prop:auts}
		The automorphism group orders of the seven near-trinions are as given in
		Table~\ref{tab:quant}, with the following group structures:
		\begin{enumerate}[label=\textup{(\arabic*)}]
			\item $\Aut_{\Fq}(\Fq^3) \cong S_3$, order $6$.
			\item $\Aut_{\Fq}(\Fq \times \Fqsq) \cong \mathbb{Z}/2$, order $2$.
			\item $\Aut_{\Fq}(\Fqcu) \cong \mathbb{Z}/3$, order $3$.
			\item $\Aut_{\Fq}(\Fq \times \Fq[\varepsilon]/(\varepsilon^2)) \cong \Fq^\times$, order $q-1$.
			\item $\Aut_{\Fq}(\Fq[\varepsilon_1,\varepsilon_2]/(\varepsilon_1,\varepsilon_2)^2) \cong \GL_2(\Fq)$, order $q(q-1)^2(q+1)$.
			\item $\Aut_{\Fq}(\Fq[x]/(x^3)) \cong \mathrm{AGL}_1(\Fq) = \Fq \rtimes \Fq^\times$, order $q(q-1)$.
			\item $\Aut_{\Fq}(\T(\Fq)) \cong \mathrm{AGL}_1(\Fq) = \Fq \rtimes \Fq^\times$, order $q(q-1)$.
		\end{enumerate}
	\end{proposition}
	
	\begin{proof}
		\textbf{(1) $\Aut_{\Fq}(\Fq^3)$.}
		Any automorphism permutes the three primitive idempotents $e_1, e_2, e_3$
		and is determined by this permutation.
		Conversely, any permutation $\sigma \in S_3$ extends to an automorphism by
		$\Fq$-linear extension of $e_i \mapsto e_{\sigma(i)}$: this preserves
		multiplication since $e_ie_j = \delta_{ij}e_i$ and $e_{\sigma(i)}e_{\sigma(j)}
		= \delta_{\sigma(i)\sigma(j)}e_{\sigma(i)} = \delta_{ij}e_{\sigma(i)}$.
		Hence $\Aut_{\Fq}(\Fq^3) \cong S_3$.
		
		\textbf{(2) $\Aut_{\Fq}(\Fq \times \Fqsq)$.}
		No automorphism interchanges the two factors (they are non-isomorphic fields).
		The $\Fq$-automorphisms of the $\Fq$ factor are trivial. The $\Fq$-automorphisms
		of $\Fqsq$ form $\mathrm{Gal}(\Fqsq/\Fq) \cong \mathbb{Z}/2$, generated by
		$a \mapsto a^q$. Hence $\Aut \cong \mathbb{Z}/2$.
		
		\textbf{(3) $\Aut_{\Fq}(\Fqcu)$.}
		$\mathrm{Gal}(\Fqcu/\Fq) \cong \mathbb{Z}/3$, generated by $a \mapsto a^q$.
		
		\textbf{(4) $\Aut_{\Fq}(\Fq \times \Fq[\varepsilon]/(\varepsilon^2))$.}
		The two central primitive idempotents $(1,0)$ and $(0,1)$ are canonically
		determined (as the unique primitive idempotents of the two minimal direct summands)
		and cannot be interchanged by any automorphism, since the local factors
		$\Fq$ and $\Fq[\varepsilon]/(\varepsilon^2)$ are non-isomorphic as $\Fq$-algebras
		(one is a field, the other is not).
		Automorphisms of $\Fq$ are trivial. An automorphism of $\Fq[\varepsilon]/(\varepsilon^2)$
		must send $\bar\varepsilon$ to an element $y$ with $y^2 = 0$ and $y \notin \Fq$
		(since $\bar\varepsilon$ satisfies $\bar\varepsilon^2 = 0$ and generates the maximal ideal).
		The elements of $\Fq[\varepsilon]/(\varepsilon^2)$ with square zero are exactly
		$\{a\bar\varepsilon : a \in \Fq\}$, and $y \notin \Fq$ forces $a \neq 0$.
		Hence $\bar\varepsilon \mapsto a\bar\varepsilon$ for $a \in \Fq^\times$, and
		$\Aut \cong \Fq^\times$, order $q-1$.
		
		\textbf{(5) $\Aut_{\Fq}(\Fq[\varepsilon_1,\varepsilon_2]/(\varepsilon_1,\varepsilon_2)^2)$.}
		Any automorphism $\phi$ fixes $1$ and acts on $J = \Fq\varepsilon_1 \oplus \Fq\varepsilon_2$
		by an invertible $\Fq$-linear map $M \in \GL_2(\Fq)$.
		Conversely, any $M \in \GL_2(\Fq)$ extends to an algebra automorphism via $1 \mapsto 1$,
		$(\varepsilon_1,\varepsilon_2) \mapsto M(\varepsilon_1,\varepsilon_2)$: the extension is
		$\Fq$-linear and bijective; it preserves multiplication since $J^2 = 0$ forces
		$\phi(xy) = \phi(0) = 0 = \phi(x)\phi(y)$ for all $x, y \in J$, and the unit is
		fixed by construction.
		Hence $\Aut \cong \GL_2(\Fq)$, order $(q^2-1)(q^2-q) = q(q-1)^2(q+1)$.
		
		\textbf{(6) $\Aut_{\Fq}(\Fq[x]/(x^3))$.}
		Any automorphism $\phi$ fixes $1$ and sends $\bar x \mapsto a\bar x + b\bar x^2$
		for some $a \in \Fq^\times$, $b \in \Fq$ (the image must be a generator of $J/J^2$,
		requiring the $\bar x$-coefficient to be nonzero).
		Every such assignment defines a valid automorphism:
		\[
		\phi(\bar x)^3 = (a\bar x + b\bar x^2)^3 = 0
		\]
		since the expansion contains only $\bar x^n$ for $n \geq 3$, and $\bar x^3 = 0$.
		Injectivity: if $\phi(c_0 + c_1\bar x + c_2\bar x^2) = 0$, reading off
		basis $\{1, \bar x, \bar x^2\}$ gives $c_0 = 0$, $c_1 a = 0$, $c_1 b + c_2 a^2 = 0$;
		since $a \neq 0$, we get $c_1 = c_2 = 0$.
		The composition law: write $\psi_{a,b}$ for the automorphism
		$\bar x \mapsto a\bar x + b\bar x^2$; computing $\psi_{c,d} \circ \psi_{a,b}$
		(applying $\psi_{a,b}$ first):
		\[
		(\psi_{c,d} \circ \psi_{a,b})(\bar x) = \psi_{c,d}(a\bar x + b\bar x^2)
		= ac\bar x + (ad + bc^2)\bar x^2,
		\]
		where the $b\bar x^2$ term contributes $bc^2\bar x^2$ because $\psi_{c,d}(\bar x)^2 = c^2\bar x^2$
		(the cross term $2cd\bar x^3$ vanishes since $\bar x^3 = 0$).
		Hence the group law is $(a_1,b_1)(a_2,b_2) = (a_1a_2, a_2b_1 + a_1^2 b_2)$.
		This is the standard affine group $\mathrm{AGL}_1(\Fq) = \Fq \rtimes \Fq^\times$,
		of order $q(q-1)$: setting $N = \{(1,b)\} \cong (\Fq,+)$ and $H = \{(a,0)\} \cong \Fq^\times$,
		a one-line conjugation in the group law gives
		$(a,0)(1,b)(a,0)^{-1} = (a, a^2 b)(a^{-1},0) = (1,ab)$,
		so $H$ acts on $N$ by $a \cdot b = ab$ (standard scaling), faithfully.
		The $a_1^2$ factor in the group law reflects the coordinate in which $\bar{x}^2$
		scales, not the action.
		
		\textbf{(7) $\Aut_{\Fq}(\T(\Fq))$.}
		Since $\Jac(\T(\Fq)) = \Fq e_{12}$ is one-dimensional, any automorphism sends
		$e_{12}$ to $\alpha e_{12}$ for some $\alpha \in \Fq^\times$, and any lift of
		$\bar{e}_{ii}$ has the form $e_{ii} + \mu e_{12}$ for some $\mu \in \Fq$.
		We first show no automorphism swaps $e_{11}$ and $e_{22}$, then identify the full group.
		
		\textit{No swap automorphism:}
		Suppose $\phi(e_{11}) = e_{22} + \lambda e_{12}$ (a lift of $\bar{e}_{22}$).
		Since $\phi(e_{12}) = \alpha e_{12}$, consistency of $\phi(e_{11}e_{12}) = \phi(e_{12})$ gives
		\[
		\phi(e_{11})\phi(e_{12}) = (e_{22}+\lambda e_{12})(\alpha e_{12})
		= \alpha e_{22}e_{12} + \alpha\lambda e_{12}^2 = 0 \neq \alpha e_{12}.
		\]
		Contradiction. So no automorphism swaps the diagonal idempotents.
		
		\textit{General automorphism:}
		Any $\phi$ fixes the residue classes of $e_{11}$ and $e_{22}$ modulo $\Jac(\T(\Fq))$,
		so $\phi(e_{11}) = e_{11} + \lambda e_{12}$ for a unique $\lambda \in \Fq$.
		Then $\phi(e_{22}) = 1 - \phi(e_{11}) = e_{22} - \lambda e_{12}$,
		and $\phi(e_{12}) = \alpha e_{12}$ for some $\alpha \in \Fq^\times$.
		
		Idempotence: using $e_{11}e_{12} = e_{12}$, $e_{12}e_{11} = 0$, $e_{12}^2 = 0$,
		\begin{align*}
			(e_{11}+\lambda e_{12})^2
			&= e_{11}^2 + \lambda e_{11}e_{12} + \lambda e_{12}e_{11} + \lambda^2 e_{12}^2 \\
			&= e_{11} + \lambda e_{12},
		\end{align*}
		as required. The relations $\phi(e_{11}e_{12}) = \phi(e_{11})\phi(e_{12})$ and
		$\phi(e_{12}e_{22}) = \phi(e_{12})\phi(e_{22})$ are verified directly:
		$(e_{11}+\lambda e_{12})(\alpha e_{12}) = \alpha e_{12}$ and
		$\alpha e_{12}(e_{22}-\lambda e_{12}) = \alpha e_{12}$;
		the remaining basis products are checked identically, so each
		$\phi_{\lambda,\alpha}$ is multiplicative.
		
		The automorphisms are $\phi_{\lambda,\alpha}$ for $\lambda \in \Fq$,
		$\alpha \in \Fq^\times$, of order $q(q-1)$.
		Composition:
		\[
		\phi_{\lambda_1,\alpha_1} \circ \phi_{\lambda_2,\alpha_2}
		: e_{12} \mapsto \alpha_2 e_{12} \mapsto \alpha_1\alpha_2 e_{12}, \quad
		e_{11} \mapsto e_{11}+\lambda_2 e_{12} \mapsto e_{11}+(\lambda_1+\alpha_1\lambda_2)e_{12}.
		\]
		So the group law is $(\lambda_1,\alpha_1)(\lambda_2,\alpha_2) = (\lambda_1+\alpha_1\lambda_2, \alpha_1\alpha_2)$,
		which is $\Fq \rtimes \Fq^\times$ (with $\Fq^\times$ acting on $\Fq$ by
		$\alpha \cdot \lambda = \alpha\lambda$), of order $q(q-1)$.
	\end{proof}
	
	\begin{remark}\label{rem:AGL}
		The automorphism groups of (NT$'6$) and (NT$'7$) are both isomorphic to
		$\mathrm{AGL}_1(\Fq) = \Fq \rtimes \Fq^\times$, the standard affine group of the line,
		with $\Fq^\times$ acting on $\Fq$ by scaling: $a \cdot b = ab$.
		Both automorphism groups are therefore the \emph{same} abstract group with
		the same action.
		A concrete identification, written in the coordinates of
		Proposition~\ref{prop:auts} --- so that $\psi_{a,b}\colon \bar x \mapsto a\bar x + b\bar x^2$
		carries the multiplicative coordinate first, while $\phi_{\lambda,\alpha}$
		carries the additive coordinate first --- is
		\[
		\Theta\colon \Aut_{\Fq}(\T(\Fq)) \xrightarrow{\;\sim\;} \Aut_{\Fq}(\Fq[x]/(x^3)),
		\qquad \Theta(\phi_{\lambda,\alpha}) = \psi_{\alpha,\,\alpha\lambda},
		\]
		with inverse $\Theta^{-1}(\psi_{a,b}) = \phi_{a^{-1}b,\,a}$.
		That $\Theta$ is a group homomorphism is checked against the two group laws
		$(\lambda_1,\alpha_1)(\lambda_2,\alpha_2) = (\lambda_1 + \alpha_1\lambda_2,\, \alpha_1\alpha_2)$
		and $(a_1,b_1)(a_2,b_2) = (a_1a_2,\, a_2b_1 + a_1^2b_2)$:
		\[
		\Theta\bigl(\phi_{\lambda_1,\alpha_1}\,\phi_{\lambda_2,\alpha_2}\bigr)
		= \Theta\bigl(\phi_{\lambda_1+\alpha_1\lambda_2,\;\alpha_1\alpha_2}\bigr)
		= \psi_{\alpha_1\alpha_2,\;\alpha_1\alpha_2\lambda_1 + \alpha_1^2\alpha_2\lambda_2},
		\]
		\[
		\Theta(\phi_{\lambda_1,\alpha_1})\,\Theta(\phi_{\lambda_2,\alpha_2})
		= \psi_{\alpha_1,\,\alpha_1\lambda_1}\,\psi_{\alpha_2,\,\alpha_2\lambda_2}
		= \psi_{\alpha_1\alpha_2,\;\alpha_2(\alpha_1\lambda_1) + \alpha_1^2(\alpha_2\lambda_2)},
		\]
		and the two subscripts agree. Bijectivity is clear.
	\end{remark}
	
	\begin{remark}[A mass formula]\label{rem:mass}
		From Table~\ref{tab:quant}, the three semisimple classes satisfy
		\[
		\sum_{A\ \mathrm{semisimple}} \frac{1}{|\Aut_{\Fq}(A)|}
		= \frac{1}{6} + \frac{1}{2} + \frac{1}{3} = 1,
		\]
		the rank-three instance of the mass formula for \'etale algebras over $\Fq$.
		Equivalently, the number of semisimple unital $\Fq$-algebra structures on
		the underlying vector space $\Fq^3$ is exactly $|\GL_3(\Fq)|$: the
		structures form $\GL_3(\Fq)$-orbits under transport of structure, and the
		orbit of $A$ has size $|\GL_3(\Fq)|/|\Aut_{\Fq}(A)|$.
	\end{remark}
	
	\section{The Unified Count Formula}\label{sec:unified}
	
	\begin{definition}
		For a field $k$, let $N_{\mathrm{ss}}(k)$ denote the number of
		$k$-algebra isomorphism classes of three-dimensional semisimple unital
		associative $k$-algebras.
	\end{definition}
	
	By Theorem~\ref{thm:WA}, $N_{\mathrm{ss}}(k)$ equals the number
	of solutions to $\sum_i n_i^2[D_i:k] = 3$ with each $D_i$ a finite-dimensional
	division $k$-algebra, counted up to reordering and $k$-isomorphism of the $D_i$
	(for $k = \Fq$, Theorem~\ref{thm:WLT} identifies the $D_i$ as the fields
	$\mathbb{F}_{q^m}$).
	Necessarily every $n_i = 1$, and every $D_i$ is a field: the dimension of a
	division algebra over its centre is a perfect square, so a division $k$-algebra of
	dimension $2$ or $3$ is commutative. Hence
	\[
	N_{\mathrm{ss}}(k) \;=\; 1 + \#\{\text{quadratic field extensions of } k\}
	+ \#\{\text{cubic field extensions of } k\},
	\]
	the extensions --- separable or not --- being counted up to $k$-isomorphism.
	
	\begin{corollary}[Unified count formula]\label{cor:unified}
		For any field $k$,
		\[
		\#\{\text{near-trinions over } k\}/\!\cong \;=\; N_{\mathrm{ss}}(k) + 4,
		\]
		where the additive constant $4$ counts the two $d = 1$ algebras and the
		two $d = 2$ algebras, which appear over every field.
		(The $d = 1$ and $d = 2$ analyses use no finiteness hypothesis on $k$:
		the Peirce decomposition and idempotent lifting are valid over any field,
		and the module-dimension obstruction ruling out $A/\Jac(A) \cong E$
		for a quadratic field extension $E/k$ holds over every field.)
		The values of $N_{\mathrm{ss}}(k)$ for the fields of primary interest are:
		\begin{center}
			\renewcommand{\arraystretch}{1.3}
			\begin{tabular}{lccc}
				\toprule
				Field $k$ & $N_{\mathrm{ss}}(k)$\rlap{${}^{\dagger}$} & Division $k$-algebras, $\dim \leq 3$ & Total \\
				\midrule
				$\CC$ & $1$ & $\CC$ only (algebraically closed) & $5$ \\
				$\RR$ & $2$ & $\RR,\, \CC$ \ (Frobenius) & $6$ \\
				$\Fq$ & $3$ & $\Fq,\, \Fqsq,\, \Fqcu$ \ (Wedderburn) & $7$ \\
				$\mathbb{Q}$ & $\infty$ & infinitely many quadratic and cubic fields & $\infty$ \\
				\bottomrule
			\end{tabular}
			
			\smallskip
			\noindent\footnotesize{${}^\dagger\,N_{\mathrm{ss}}(k)$ counts solutions to
				$3 = \sum_i n_i^2[D_i:k]$ with each $D_i$ a finite-dimensional division
				$k$-algebra; see Theorem~\ref{thm:WA}.}
		\end{center}
		All variation across fields is confined to the semisimple stratum.
	\end{corollary}
	
	\begin{proof}
		The $d = 1$ and $d = 2$ strata contribute exactly four algebras over every field,
		by the Peirce argument (Proposition~\ref{prop:d1}) and the local
		analysis (Proposition~\ref{prop:d2}), both of which are characteristic-independent
		and use no finiteness hypothesis on $k$.
		(Propositions~\ref{prop:d1} and~\ref{prop:Fqsqimp} are stated over $\Fq$,
		but their proofs use only the Peirce decomposition, idempotent lifting, and
		the module-dimension obstruction, all valid over any field.)
		The values of $N_{\mathrm{ss}}$ follow from:
		$\CC$ is algebraically closed and therefore has no proper finite extensions,
		so only $\CC^3$;
		$\RR$ has the Frobenius constraint \cite{Frobenius1878} giving $\RR^3$ and $\RR\times\CC$;
		$\Fq$ has Proposition~\ref{prop:d0} giving the three listed algebras;
		$\mathbb{Q}$ has infinitely many quadratic and cubic extensions, so
		$N_{\mathrm{ss}}(\mathbb{Q}) = \infty$, as discussed in Section~\ref{sec:future}.
	\end{proof}
	
	\section{The Galois-Forms Audit}\label{sec:forms}
	
	The count of seven admits a second derivation, by Galois descent from the
	algebraic closure, which isolates the structural reason that all
	field-dependence concentrates in the semisimple stratum.
	
	Let $\Fqbar$ be an algebraic closure of $\Fq$. Over $\Fqbar$, as over any
	algebraically closed field, Corollary~\ref{cor:unified} gives
	$N_{\mathrm{ss}} = 1$ and hence exactly five near-trinions:
	\[
	\Fqbar^3, \qquad
	\Fqbar \times \Fqbar[\varepsilon]/(\varepsilon^2), \qquad
	\Fqbar[\varepsilon_1,\varepsilon_2]/(\varepsilon_1,\varepsilon_2)^2, \qquad
	\Fqbar[x]/(x^3), \qquad
	\T(\Fqbar).
	\]
	Extension of scalars carries each near-trinion over $\Fq$ to exactly one of
	the five ($\Fq$ is perfect, so
	$\Jac(A) \otimes_{\Fq} \Fqbar = \Jac(A \otimes_{\Fq} \Fqbar)$ and the
	strata match): \textnormal{(NT$'1$)}--\textnormal{(NT$'3$)} become
	$\Fqbar^3$, and \textnormal{(NT$'4$)}--\textnormal{(NT$'7$)} become the
	remaining four in order. The classification over $\Fq$ is therefore the
	determination of the $\Fq$-forms of the five: for a near-trinion $B$ over
	$\Fqbar$, the $\Fq$-algebras $A$ with $A \otimes_{\Fq} \Fqbar \cong B$ are
	classified up to isomorphism by the continuous cohomology set
	$H^1(\mathrm{Gal}(\Fqbar/\Fq), \Aut_{\Fqbar}(B))$, where
	$\mathrm{Gal}(\Fqbar/\Fq) \cong \widehat{\mathbb{Z}}$ is topologically
	generated by the Frobenius $a \mapsto a^q$ \cite[Ch.~III]{Serre1997}.
	
	\emph{The four non-\'etale classes.}
	The computations of Proposition~\ref{prop:auts}(4)--(7), carried out
	verbatim over $\Fqbar$, exhibit the automorphism groups of the last four
	algebras as the $\Fqbar$-points of smooth connected algebraic groups
	defined over $\Fq$:
	\[
	\mathbb{G}_m, \qquad \GL_2, \qquad
	\mathrm{AGL}_1 = \mathbb{G}_a \rtimes \mathbb{G}_m, \qquad \mathrm{AGL}_1,
	\]
	respectively. By Lang's theorem \cite{Lang1956}, $H^1(\Fq, G) = 1$ for
	every smooth connected algebraic group $G$ over $\Fq$, so each of the four
	has a unique $\Fq$-form --- namely \textnormal{(NT$'4$)}--\textnormal{(NT$'7$)}.
	Over finite fields, the additive constant $4$ of
	Corollary~\ref{cor:unified} is thus an instance of Lang's theorem.

	Only the groups of $\Fqbar$-points enter this argument, with Frobenius acting
	on the coordinates of Proposition~\ref{prop:auts}: since $\Fq$ is perfect, every
	form is split by the Galois extension $\Fqbar/\Fq$ and is classified by the
	Galois cohomology of the abstract group $\Aut_{\Fqbar}(B)$. The automorphism
	group \emph{schemes} are not all smooth: in characteristic~$2$ the dual numbers
	acquire the infinitesimal automorphisms $\varepsilon \mapsto \varepsilon + c$
	with $c^2 = 0$, and in characteristic~$3$ the algebra $\Fq[x]/(x^3)$ acquires
	$x \mapsto x + c$ with $c^3 = 0$, so that the derivation algebra of
	\textnormal{(NT$'4$)} has dimension $2 > 1$ in characteristic~$2$ and that of
	\textnormal{(NT$'6$)} has dimension $3 > 2$ in characteristic~$3$. These
	infinitesimal automorphisms have no nontrivial $\Fqbar$-points and do not
	affect the descent.

	\emph{The \'etale class.}
	For the split \'etale algebra, $\Aut(\Fqbar^3) \cong S_3$, permuting the
	three primitive idempotents; the group is finite, and the Galois action is
	trivial, the idempotents of $\Fq^3 \otimes_{\Fq} \Fqbar$ being defined
	over the prime field. Hence
	\[
	H^1(\widehat{\mathbb{Z}}, S_3)
	= \mathrm{Hom}_{\mathrm{cont}}(\widehat{\mathbb{Z}}, S_3)/\textnormal{conjugacy}
	= \{\textnormal{conjugacy classes of } S_3\},
	\]
	a continuous homomorphism from $\widehat{\mathbb{Z}}$ being determined by
	the image of the Frobenius generator. The three conjugacy classes are
	matched to the three semisimple near-trinions by the cycle type of
	Frobenius on the geometric idempotents: the identity yields $\Fq^3$, a
	transposition yields $\Fq \times \Fqsq$, and a $3$-cycle yields $\Fqcu$.
	
	The audit also recovers the semisimple automorphism groups: the
	$\Fq$-automorphism group of the form attached to $g \in S_3$ is the fixed
	group of the $g$-twisted Frobenius action, namely the centralizer
	$C_{S_3}(g)$ --- of order $6$, $2$, $3$ in the three cases --- matching the
	semisimple entries of Table~\ref{tab:quant}; and since
	$|[g]| \cdot |C_{S_3}(g)| = |S_3|$, the mass formula of
	Remark~\ref{rem:mass} is the class equation $1 + 3 + 2 = 6$ of $S_3$.
	
	The audit balances: the five classes over $\Fqbar$ acquire
	$3 + 1 + 1 + 1 + 1 = 7$ forms over $\Fq$, in agreement with the Main
	Theorem. All field-dependence traces to the single disconnected
	automorphism group in the list: the \'etale point $\Fqbar^3$ alone has
	nontrivial Galois cohomology over a finite field.
	
	\section{Directions for Further Work}\label{sec:future}
	
	Two extensions of the present classification are natural.
	
	\emph{Higher dimensions.}
	The four-dimensional case over $\Fq$ is substantially harder: Wedderburn--Artin
	admits more semisimple decompositions ($4 = 1+1+1+1, 1+1+2, 1+3, 2+2, 4$, the
	last realized both by $\mathbb{F}_{q^4}$ and by $M_2(\Fq)$),
	the $d = 1$ stratum has a richer family of Peirce configurations, and
	a $d = 3$ local stratum (with three-dimensional radical) appears for the first time.
	Classifications of unital associative algebras of dimension $\leq 5$
	over algebraically closed fields are known, the dimension-five case being due
	to Mazzola \cite{Mazzola1979}; for commutative algebras up to rank 6 over an
	algebraically closed field, see Poonen \cite{Poonen2008}.
	Of the strata of the four-dimensional problem over $\Fq$, the $d = 3$ local
	stratum is published: by unitalization it is the classification of
	three-dimensional nilpotent associative algebras, carried out over arbitrary
	fields (including characteristic 2) by de Graaf~\cite{deGraaf2018}, with
	$q + 6$ classes for $q$ odd and $q + 5$ for $q$ even; see also Kruse and
	Price~\cite{KrusePrice1969}. What remains is the assembly: we have not
	located a published classification of all four-dimensional unital
	associative $\Fq$-algebras.
	
	\emph{The classification over $\mathbb{Q}$.}
	Over $\mathbb{Q}$, the formula of Corollary~\ref{cor:unified} gives $\infty$,
	since infinitely many quadratic and cubic number fields $L/\mathbb{Q}$ each
	contribute a semisimple algebra $\mathbb{Q} \times L$ or $L$ to the $d = 0$ stratum.
	The near-trinion problem over $\mathbb{Q}$ is therefore an arithmetic question
	--- a parametrization of quadratic and cubic extensions --- and lies outside
	the scope of the present structural approach.
	
	\section*{Acknowledgements}
	
	The author thanks the organizers of the AMS Special Session on Quaternions
	at the January 2024 Joint Mathematics Meetings in San Francisco, whose questions
	about what occupies dimension three in the absence of a division algebra initiated
	the foundational work on which this paper builds.

\end{document}